\documentclass[11pt]{article}
\usepackage[a4paper,margin=27mm,top=23mm,bottom=23mm]{geometry}
\usepackage{amsmath,amsthm,amssymb}
\usepackage[colorlinks=true,linkcolor=blue,citecolor=blue,urlcolor=blue]{hyperref}
\hypersetup{pdftitle={Long properly colored paths in connected graphs},
  pdfauthor={Tingting Han, Ruonan Li, Bo Ning}}
\newtheorem{theorem}{Theorem}[section]
\newtheorem{conjecture}[theorem]{Conjecture}
\newtheorem{lemma}{Lemma}[section]
\newtheorem{claim}{Claim}[section]
\newcommand{\fw}{\overrightarrow C}
\newcommand{\bw}{\overleftarrow C}
\newcommand{\cm}{c_-}
\newcommand{\cp}{c_+}
\newcommand{\dc}{\delta^c}
\title{Long properly colored paths in connected graphs}
\author{Tingting Han \qquad Ruonan Li \qquad Bo Ning}
\date{}
\begin{document}
\maketitle
\vspace{-2.15em}
\begin{abstract}
Let $G$ be a connected edge-colored graph of order $n$ and minimum
color degree $d$. We prove a conjecture of Lo that $G$ contains a
properly colored Hamilton cycle or a properly colored path of length
$\lfloor 3d/2\rfloor$. In particular, $d\ge 2n/3$ suffices for a
properly colored Hamilton cycle when $n\ge3$. Both bounds are sharp.
\end{abstract}
\section{Introduction}

All graphs are finite and simple. Let $G$ be a graph of order $n$
with an arbitrary edge-coloring $c$. The \emph{color degree}
$d_G^c(x)$ counts the distinct colors on edges incident with $x$.
Put $d=\dc(G)=\min_{x\in V(G)}d_G^c(x)$. A subgraph is
\emph{rainbow} if its edges have distinct colors and \emph{properly
colored} if adjacent edges have distinct colors.

The existence of properly colored paths and cycles has been a hot topic in the past decades. One one hand, it extends the paths and cycles problems in graphs and digraphs~\cite{Cada20,FujitaM,HanZBL,LHY22,L21,LiBYY,LiLZ}; on the other hand, it has many applications, to model DNA physical mapping~\cite{P95}, RNA secondary structures~\cite{OV96}, information dissemination in networks~\cite{LD93} and networks subject to homogeneous faults~\cite{HWCZ16,WY11}. 
In 1997, Yeo~\cite{Y97} characterized the structure of edge-colored graphs that contain no properly colored cycles. Li and Ning~\cite{LN22} obtained an alternative proof in 2022. Recently, this fundamental result was used in linear logic~\cite{DLTV25}. 

Rainbow paths and cycles, as special cases of properly coloured subgraphs, also attract much attention. Chen and Li \cite[Conjecture~5.3]{CL05} conjectured that $d\ge3$
guarantees a rainbow path of length at least $d-1$.
They proved this for $3\le d\le7$ and, for $d\ge8$, obtained first
$\lceil3d/5\rceil+1$ \cite{CL05} and later $\lceil2d/3\rceil+1$
\cite{CL16}. For $C_4$-free graphs, Babu, Chandran and Rajendraprasad
\cite{BCR} obtained $d-o(d)$. The same bound holds for every properly
edge-coloured $d$-regular graph by a theorem of Buci\'c, Frederickson,
M\"uyesser, Pokrovskiy and Yepremyan \cite{BFMPY}. For properly
edge-coloured complete graphs, Bowtell, Montgomery, M\"uyesser and
Pokrovskiy \cite{BMMP} proved Andersen's conjecture for all sufficiently large $n$, obtaining a rainbow path of length $n-2$.

In this paper, we study the existence of properly colored paths and cycles under the minimum color degree condition. This problem is nontrival even restricted to edge-colored complete graphs. Fujita and Maganent \cite{FujitaM} conjectured that each edge-colored complete graph $G$ with minimum color degree at least $(|G|+1)/2$ contains properly colored cycles of  all lengths from $3$ to $n$. Despite many progresses \cite{CL21,GHYNC24,LHY22,L21,LBXZ17,Lo}, the conjecture is still open.

When release the complete graph restriction, inspired by the classical Dirac's Theorem, Wang and Li
\cite[Conjecture~2.6]{WL} asked whether an edge-colored graph $G$ with $\dc(G)\ge |G|/2$ contains a
properly colored Hamilton cycle. The following construction of Lo
answers their question by showing that there is an edge-colored graph $G$ with $\delta^c(G)=\lfloor2|G|/3\rfloor$ without containing a properly colored Hamilton cycle.

Let $1\le d<n$. Take a clique $X=\{x_1,\ldots,x_d\}$ whose edges
all have distinct colors and an independent set $Y$ of order $n-d$.
Join each $x_i$ to all vertices of $Y$ in a new color $c_i$, with
$c_1,\ldots,c_d$ distinct. Then $\dc(G)=d$. When $|Y|\ge d$ the
edges between $X$ and $Y$ contain a rainbow matching saturating $X$.
On a properly colored path, however, two successive visits to $Y$
must be separated by at least two vertices of $X$. Thus, every such path
has length at most $\lfloor3d/2\rfloor$ (see \cite[Example~1.8]{Lo14}).
The same restriction on cycles rules out a properly colored
$2$-factor when $3d<2n$ \cite{LoD}.

Lo \cite[Conjecture~1.9]{Lo14} conjectured that this path bound is
sharp for connected graphs without a properly colored Hamilton cycle.

\begin{conjecture}\label{conj:lo}
Every connected edge-colored graph $G$ of minimum color degree $d$
contains a properly colored Hamilton cycle or a properly colored
path of length $\lfloor3d/2\rfloor$.
\end{conjecture}

Connectedness above is necessary. For $d\ge2$, two disjoint rainbow copies
of $K_{d+1}$ have minimum color degree $d$ and longest path of length $d$.

For $d\ge2$, Wang and Li \cite[Theorem~2.4]{WL} found a properly
colored path of length $2d$ or a properly colored cycle of length
at least $\lceil 2d/3\rceil+1$. Lo \cite[Theorem~1.2 and Example~1.3]{Lo14}
raised the latter bound to $d+1$ and showed that both bounds are sharp.
For triangle-free graphs the corresponding bounds are $4d-2$ and $2d-2$
by Ding, Wang and Yan \cite{DWY}. 

When $d\ge2n/3$, the conjecture requires a properly colored Hamilton
cycle. Lo \cite{LoD} proved that this condition forces a properly
colored $2$-factor. For fixed $\varepsilon>0$ and sufficiently large
$n$, he found properly colored cycles of all lengths from $3$ to $n$
if $d\ge(2/3+\varepsilon)n$. He restated his conjecture in
\cite[Conjecture~1.1]{Lo19} and proved the following result.

\begin{theorem}[Lo {\cite[Theorem~1.2]{Lo19}}]\label{loLong}
For every $\varepsilon>0$ there exists $n_0$ such that every
edge-colored graph of order $n\ge n_0$ and minimum color degree
$d\ge(1/2+\varepsilon)n$ contains a properly colored cycle of length
at least $\min\{n,\lfloor3d/2\rfloor\}$.
\end{theorem}

Theorem~\ref{loLong} proves  Conjecture \ref{conj:lo} when $d>n/2$ \cite{Lo19} and $n$ is large.
Lo also asked about $d<n/2$, where a properly colored cycle
may not exist \cite[Proposition~2.2]{WL}. We prove the following
two results for all orders.

\begin{theorem}\label{improved}
Every connected edge-colored graph of order $n$ and minimum color
degree $d$ contains a properly colored path of length at least
$\min\{n-1,\lfloor3d/2\rfloor\}$.
\end{theorem}

For $n\ge3$ the sharp minimum color degree thresholds for a properly
colored Hamilton path in a connected graph and for a properly colored
Hamilton cycle are $\lceil 2(n-1)/3\rceil$ and $\lceil 2n/3\rceil$,
respectively, by Lo's construction and the next theorem.

\begin{theorem}\label{ham}
Every edge-colored graph of order $n\ge3$ with minimum color degree
$d\ge2n/3$ contains a properly colored Hamilton cycle.
\end{theorem}
With these two results, we resolve Conjecture \ref{conj:lo}.

\begin{theorem}\label{lo}
    Conjecture \ref{conj:lo} is true.
\end{theorem}

\begin{proof}[Proof of Theorem~\ref{lo}]
\renewcommand{\qedsymbol}{$\blacksquare$}
If $n>\lfloor3d/2\rfloor$, take a subpath of the path given by
Theorem~\ref{improved}. Otherwise $3d\ge2n$ and Theorem~\ref{ham}
applies.
\end{proof}

In Lo's construction above, take $n=3k+1$ and $d=2k$.
Let $X=\{x_1,\ldots,x_{2k}\}$ be the vertex set of the
clique and $Y=\{y_0,\ldots,y_k\}$ the independent set
of the remaining $k+1$ vertices.
The paths $y_{i-1}x_{2i-1}x_{2i}y_i$, $1\le i\le k$,
concatenate to form a properly colored Hamilton path,
yet no properly colored $2$-factor exists. 
Even at $d=2n/3$ a single exchange need not join the two cycles
of a properly colored $2$-factor. For $k\ge4$ take a clique on
$x_1,\ldots,x_{2k+1}$ and a disjoint cycle of order $k-1$, with
all edges differently colored. Join each cycle vertex to any $2k-2$
clique vertices, giving each new edge at $x_i$ the color of
$x_ix_{i+1}$ (indices modulo $2k+1$). Then $n=3k$ and $d=2k$.
On deleting $x_ix_{i+1}$ from the clique cycle in subscript order,
every joining edge at $x_{i+1}$ conflicts with $x_{i+1}x_{i+2}$.
Instead take the clique cycle in steps of two. The ends of an edge
of the smaller cycle each have $2k-2$ neighbors on it. Since
$2(2k-2)>2k+1$, one end has a neighbor whose successor is adjacent
to the other end, and neither joining color occurs on this new cycle.

We follow Bondy and Murty \cite{BM}. For a graph $H$, put
$v(H)=|V(H)|$, $e(H)=|E(H)|$ and $d_H(x)=|N_H(x)|$, where
$N_H(x)$ is the set of neighbors of $x$. We write $H[S]$ for the
subgraph induced by $S$ and $H\setminus e$ for $H$ with edge $e$
deleted. Lengths count edges. On an oriented cycle $C$, $x^-,x^+$
denote the predecessor and successor of $x$, and $x\fw y,x\bw y$
the forward and backward segments from $x$ to $y$. We write $r_+=\max\{r,0\}$.

In Section~\ref{sketch}, we outline the proofs. In Section~\ref{pre}, we study
the possible ends of longest properly colored paths obtained from a
cycle and an attached path. We prove Theorem~\ref{improved} in
Section~\ref{path} and Theorem~\ref{ham} in Section~\ref{cycle}.

\section{Sketch of proofs}\label{sketch}

Let $P$ be a longest properly colored path and put $m=v(P)$. In both
proofs we may assume that $m\le 3d/2$ and that $G$ has no properly
colored Hamilton cycle. Write $m=d+t$. A properly colored path outside a cycle is attached to it if an
edge from one end to the cycle has a color different from the
terminal color at that end. For a single vertex, any edge to the
cycle suffices. By Lo's decomposition
\cite[Lemma~3.2]{Lo14}, the vertices of such a longest path can be covered by a properly colored cycle $C$ and a properly colored path $Q$
attached to $C$. We choose $C$ as long as possible. Write $S$ for
the union of their vertex sets.

Starting at one end of $Q$, we traverse $Q$, enter $C$ and go round
it in either direction allowed by the color of the entering edge.
This gives two sets of possible last vertices, $A$ and $B$, according
to the direction used. At each such vertex $x$ we can choose $d$
neighbors in $S$ joined to $x$ in distinct colors, including its
two cycle neighbors. Thus exactly $t$
vertices of $S$, including $x$ itself, are omitted at $x$. Lo's restriction on edges within $A$ or within $B$
\cite[Section~5]{Lo14} forces an omission for every nonconsecutive
pair in the same set. The difficulty is to account for pairs with one
vertex in each set.

In a counterexample to Theorem~\ref{improved} we have $m<n$. If $Q$ consists of a single
vertex, we can use a second
vertex outside $C$ to obtain further possible ends. If the two
outside vertices give the same end with the same terminal color,
that end must omit both of them. Counting
these omissions rules out this case at the start of Section~\ref{path}.

For a longer $Q$ we can enter $C$ from either end of $Q$. Consider
a nonconsecutive pair $x\in A$, $y\in B$ for which each vertex
chooses the other.
If we can use different ends of $Q$ for the two entries, the chord
$xy$ closes one arc of $C$ and $Q$ closes the complementary interval.
The two cycles cover $S$. We call such a pair
\emph{mixed}. The estimate \eqref{exactbound} gives a lower bound on their number.

By Lemma~\ref{small}, no vertex on the smaller of the two cycles has
a neighbor outside $S$. Thus a longest path attached to $S$ from
outside restricts the union of the smaller cycles arising from all
mixed pairs. To bound the number of pairs, we move $x$ one step
forward and $y$ one step backward on $C$. When the two shifted
vertices belong to $A\cup B$ and both $x$ and $y$ have suitable
second partners, the shifted vertices cannot be adjacent.
Counting first the pairs in the interior of the intervals and then
those at their ends gives the upper bound \eqref{nest}, which
contradicts \eqref{exactbound} once the omissions are taken into account.

For Theorem~\ref{ham} we have $d\ge2n/3$, so Theorem~\ref{improved}
gives $m=n$. We can use
the color degree of every vertex of $C$. Orient $C$.
For each edge $zz^+$ and each possible end $x$, we consider two conditions,
one at $z$ and one at $z^+$. Each requires that the corresponding
endpoint be a chosen neighbor of $x$ and that the edge joining it
to $x$ differ in color from the cycle edge that remains at that
endpoint after deleting $zz^+$. Each chosen chord
contributes to the count at one or both cycle edges incident with its other end. If a color
conflict prevents one of these uses, the chord must be omitted at
that end. On the other hand, for a fixed edge of $C$ at most one vertex of
$A$ and at most one of $B$ can satisfy both conditions. We obtain a further
restriction by exchanging one vertex of $C$ for all of $Q$. Comparing the
two counts shows that $Q$ has only one vertex (Lemma~\ref{almost}).

Let $v$ be this vertex. Two edges from $v$ of the same color cannot
be used together. We read all the incident colors in the cyclic order of the
neighbors of $v$ on $C$. Within a run of one color we switch an
edge of $C$ with an edge elsewhere on the cycle. For distinct runs
of the same color the difficulty is that several ends can satisfy both
conditions at the same edge of $C$. If this happens repeatedly, we construct a
cycle missing one whole run and distinguish two cases. For a singleton the new cycle misses just one vertex. The extremal
choice of $C$ bounds the number of rows representing that vertex.
For a longer run we try to reinsert it in reverse order. This and
the earlier switches force omissions in opposite directions at the
two ends, so we can count them together.

\section{Cycles and attached paths}\label{pre}

Let $G$ be a counterexample to Theorem~\ref{improved} or
Theorem~\ref{ham}. It is connected, since in Theorem~\ref{ham}
the minimum degree is at least $2n/3$. There is no properly
colored Hamilton cycle. Every properly colored path has order
at most $3d/2$, and in Theorem~\ref{improved} also less than $n$.
By Lo's observation following \cite[Conjecture~1.9]{Lo14}
we may assume $d\ge4$.

Pass to a connected spanning subgraph with minimum color degree
at least $d$ and as few edges as possible, still denoted by $G$.
Its minimum color degree is still $d$.
If it has a cut edge, extend it greedily on both sides. After
$j<d-1$ steps on either side the visited vertices there and the
incoming edge exclude at most $j+1$ colors. The two extensions
lie in different components after deleting the edge, giving a
properly colored path of length $2d-1$, a contradiction. Thus
deleting any edge decreases the color degree at an end, so every
nontrivial monochromatic component is a star \cite[Section~2]{Lo19}.
We call this the \emph{star property}.

Write $m=d+t$ for the maximum order of a properly colored path,
so $2t\le d$. A properly colored cycle of order $m$ would be
non-spanning. Entering it from outside and traversing it in a
compatible direction would give a longer path.

For an edge $xy\in E(G)$, we write $c(xy)$ for its color. A properly colored path $Q=y_1\ldots y_{h+1}$ outside a vertex
set $L$ is \emph{attached} to $L$ at $y_1$ if $y_1$ has a neighbor
$z\in L$ with $c(y_1z)\ne c(y_1y_2)$ when $h\ge1$. For $h=0$
only a neighbor in $L$ is required. Attachment to a cycle means
attachment to its vertex set.

A longest properly coloured path $P$ is maximal in Lo's sense
\cite{Lo14}, since rotations and reversal preserve its order.
At each end take one neighbour of each incident colour, including
the neighbour on $P$. All lie on $P$, as an edge leaving $P$ at an
end must have its \emph{terminal colour}, the colour of the path
edge there. These two sets intersect in at least $2d-m\ge d/2\ge2$
vertices. Of two in path order, taking the earlier for the last
end and the later for the first gives a crossing. Since $m\le2d$,
Lo's lemma \cite[Lemma~3.2]{Lo14} partitions $V(P)$ into a properly
coloured cycle $C$ of order at least $d+1$ and an attached properly
coloured path $Q$. Here $Q$ is nonempty as $v(C)<m$. A singleton
$Q$ has a neighbour on $C$ along $P$.

Among all properly colored cycles $C$ and attached properly colored
paths $Q$ with $v(C)+v(Q)=m$, maximize $p=v(C)$,
allowing $S=V(C)\cup V(Q)$ to vary. Write $Q=y_1\ldots y_{h+1}$
with $y_1$ attached to $C$, and put $v=y_{h+1}$. Then
$p=d+t-h-1$ and $0\le h\le t-2$. Traversing $Q$ backwards and
then $C$ makes $v$ an end of a longest properly colored path on
$S$, so all its incident colors occur on edges into $S$. At
most $h$ occur on edges into $Q$. Choose $d'=d-h$ edges from $v$
to $C$ in distinct colors absent from its edges into $Q$. If
$h>0$, traversing $Q$ from $y_1$ and using one such edge makes
$y_1$ an end as well, so we can make the same choice there.

There is no properly colored cycle on $V(C)$ together with one
end of $Q$. For $h=0$ such a cycle would cover $S$. For $h>0$
the rest of $Q$ would still be attached, contrary to the choice of $p$.

Orient $C$ and put $\cm(x)=c(x^-x)$ and $\cp(x)=c(xx^+)$. We write $x^{++}=(x^+)^+$ and $x^{--}=(x^-)^-$, and so on. When $x=y$, both $x\fw y$ and $x\bw y$ are trivial.

Mark each of the $d'$ chosen neighbors $z$ of $v$ with a sign
giving an allowed direction of traversal of $C$ from $z$.
A plus is allowed if $c(vz)\ne\cp(z)$ and a minus if
$c(vz)\ne\cm(z)$. Choose one sign when both are possible.
The position and sign together form a \emph{mark} supplied by $v$.
A plus at $z$ occupies $z^-z$ and defines the end $z^-$, while a minus occupies
$zz^+$ and defines $z^+$. Indeed, for the sets
\[
 A=\{z^-:z\text{ bears a plus}\},\qquad
 B=\{z^+:z\text{ bears a minus}\},
\]
the path $Qx^+\fw x$ for $x\in A$ ends in color $\cm(x)$, and
$Qx^-\bw x$ for $x\in B$ ends in color $\cp(x)$.
Both paths are properly colored and cover $S$.

No minus is immediately followed by a plus, since we could insert
$v$ between the two positions. Thus the occupied edges are distinct.
Put $U=A\cup B$ and $I=A\cap B$. Each vertex
in $I$ is unmarked, with a minus just before it and a plus just after
it. For this single set of marks we have $|U|+|I|=d'$ and $|I|\le p-d'=t-1$.

For each $x\in U$, choose a set $N_x\subseteq N_G(x)\cap S$ of $d$
vertices joined to $x$ in distinct colors. We say that $x$ \emph{represents}
$z$ if $z\in N_x$. Include both cycle neighbors first. Next consider
the ends of $Q$ adjacent to $x$, including each if its color at $x$
is still unrepresented. We can do this since $d\ge4$.
In particular, any represented chord at $x$ avoids both cycle
colors and the colors of all edges from $x$ to the ends of $Q$. We regard $N_x$ as \emph{row~$x$}, with columns indexed by $S$.
If $z\in S\setminus N_x$, we say that $x$ omits $z$
and call $(x,z)$ an \emph{omission} in row $x$ and column $z$.
Each row has $t$ omissions, including $(x,x)$. We shall use this
terminology with other sets of representatives as well.

\begin{claim}\label{same}
If $x,y\in A$ and $xy\in E(G)$, then
$c(xy)\in\{\cm(x),\cm(y)\}$. For $x,y\in B$ the analogous assertion
holds with $\cp$ in place of $\cm$. Consequently $I$ is independent.
\end{claim}

\begin{proof}
Let $x,y\in A$ with $xy\in E(G)$. Suppose to the contrary
that $c(xy)\notin\{c_-(x),c_-(y)\}$. Then $x$ and $y$
are not consecutive on $C$. Since $x,y\in A$, both $x^+$
and $y^+$ are marked with a plus. Hence
$c(vx^+)\ne c_+(x^+)$ and $c(vy^+)\ne c_+(y^+)$.
Moreover, $c(vx^+)\ne c(vy^+)$ by the choice of the
marked edges. It follows that
$v\,x^+\fw y\,x\overleftarrow{C}y^+\,v$
is a properly colored cycle on $V(C)\cup\{v\}$,
a contradiction. Reversing the orientation of $C$ gives
the assertion for $B$.

It remains to show that $I$ is independent.
Let $x,y\in I$. Since each vertex of $I$ is unmarked
and both its cycle neighbors are marked, $x$ and $y$
are not consecutive on $C$. If $xy\in E(G)$, then
the above assertions imply that
$c(xy)\in\{c_-(x),c_-(y)\}\cap\{c_+(x),c_+(y)\}.$
Since $C$ is properly colored, $xy$ must repeat a cycle
color at each end, contrary to the star property.
\end{proof}

We shall also use both ends of $Q$ as suppliers when $h\ge1$,
choosing $d'$ edges at each end by the same rule and taking the
union of the marks. No edge receives opposite signs from the two
ends, since otherwise we could insert $Q$ into $C$ to obtain a
properly colored cycle on $S$. Claim~\ref{same} still holds. Indeed,
if the plus at $x^+$ and that at $y^+$ come from different ends and
the assertion fails, the path $x^+\fw y\,x\bw y^+$ closes through
$Q$, giving a properly colored cycle on $S$. Here $x,y$ cannot be consecutive, since a cycle edge already
satisfies the assertion.

For $x$ defined by a mark from $v$ and $1\le i\le h$ we have
\begin{equation}\label{tail}
 y_i\in N_x\quad\Longrightarrow\quad c(xy_i)=c(y_iy_{i+1}).
\end{equation}
Indeed, $xy_i$ avoids the terminal color at $x$ on the path from
$y_1$ defined by this mark. If the equality fails, $xy_i$ closes
the segment from $y_i$ to $x$ to a properly colored cycle of order
$p+h+2-i>p$. For $i=1$ this cycle covers $S$. For $i>1$ the remaining
path $y_{i-1}\ldots y_1$ attaches via $y_{i-1}y_i$, contradicting
the choice of $p$.

For each row $x$ and each edge $zz^+$ of $C$, consider the
following two conditions
\begin{equation}\label{tests}
 z\in N_x,\quad c(xz)\ne c_-(z)
 \qquad\text{and}\qquad
 z^+\in N_x,\quad c(xz^+)\ne c_+(z^+).
\end{equation}
The color inequalities ensure that, after deleting $zz^+$,
the edges $xz$ and $xz^+$ differ in color from the remaining
cycle edges at $z$ and $z^+$, respectively.

\begin{claim}\label{cut}
Suppose that one or both ends of $Q$ supply marks.
For any edge $zz^+$ of $C$, at most one row in $A$
satisfies both conditions in \eqref{tests}, and none does
if $z\in A$. Similarly, at most one row in $B$ satisfies
both conditions, and none does if $z^+\in B$.
\end{claim}

\begin{proof}
Suppose two vertices $x,y\in A$ satisfy both conditions in \eqref{tests} and occur in this
order on $z^+\fw z$. Neither is $z$ or $z^+$ since $G$ has no loops.
The first condition excludes $z^-$ and the second excludes $z^{++}$.
Choose suppliers for the plus marks at $x^+$ and $y^+$. Let $Q'$
be $Q$ traversed from the supplier at $y^+$ to the supplier at $x^+$,
or the single common supplier if they coincide. Consider the cycle
\begin{equation}\label{cutcycle}
 z^+\fw x\,z\bw y^+\,Q'\,x^+\fw y\,z^+ .
\end{equation}
The three arcs partition $C$. At $z,z^+$ the joins are proper by
\eqref{tests}. The chords $xz$ and $yz^+$ avoid both cycle colors
at $x$ and $y$, respectively. The plus signs give the required joins
at $y^+$ and $x^+$, except possibly when $x^+=y$. In this case
the chord $yz^+$ avoids the color of the edge from $Q'$ to $y$
by the choice of $N_y$. At a single supplier
the two marked edges have distinct colors, and at distinct suppliers
each avoids the incident path color. This gives a forbidden properly
colored cycle on $S$ or on $V(C)$ together with one end of $Q$.
If $z\in A$, even one such row is impossible by Claim~\ref{same}
applied to $xz$. Reversing $C$ proves the assertions for $B$.
\end{proof}

\begin{lemma}\label{small}
Let $G$ be connected with $\dc(G)=d\ge4$. Let $S$ be the vertex set
of a longest properly colored path of order $m=d+t<n$, where $2t\le d$.
Let $\rho$ be the maximum order of a properly colored path outside $S$
attached to $S$. Let $Z$ be the vertices of $S$ without a neighbor
outside $S$. Then $|Z|\le t+\rho-1$. If $S$ is the disjoint union of
the vertex sets of two properly colored cycles $C_1,C_2$ with
$v(C_1)\le v(C_2)$, then $V(C_1)\subseteq Z$ and
\[
 \rho\le q:=v(C_1)\le (3t-d+\rho-1)/2.
\]
\end{lemma}

\begin{proof}
Take a path $R$ of order $\rho$ attached to $S$ at its first vertex,
with last vertex $w$. Such a path exists by connectedness.
Every color at $w$ absent from its edges into $R$ occurs on an edge
to $S$, or we could extend $R$. For $\rho=1$ fix an attaching edge
and apply this to every other color. Thus $w$ has at least $d-\rho+1$
neighbors in $S$ in distinct colors, giving $|Z|\le t+\rho-1$.
Now let $C_1,C_2$ be as stated. An edge joins them since $G[S]$ has a
spanning path. No properly colored cycle covers $S$, as we could
enter it from outside.

We claim that if either cycle has order less than $d$, all its
vertices lie in $Z$. Traverse both cycles using the joining edge,
choosing compatible directions and finishing on the cycle in question.
The resulting longest path ends at some vertex $x$ of this cycle.
At least $d$ colors occur at $x$ on edges into $S$, of which at most
$d-2$ occur on edges within its cycle. Thus we can enter this cycle
at $x$ from the other cycle in at least two colors. Either direction
of traversal is therefore possible, so either cycle neighbor of $x$
can be the new end. Repeating this argument round the cycle gives
every vertex as an end with each of the two terminal colors.
An edge to a vertex outside $S$ would extend one of these paths.

Since $q\le m/2<d$, we have $V(C_1)\subseteq Z$. Connectedness gives
$S\ne Z$, so $v(C_2)\ge d$ and $q\le t$. The path $R$ attaches to $C_2$,
whence $v(C_2)+\rho\le m$ and $\rho\le q$.
There is no properly colored cycle on $V(C_2)\cup\{w\}$ since we
could join it to $C_1$ to obtain a longer path. Orient $C_2$ and mark
$d-\rho+1$ neighbors of $w$ on $C_2$ by the rule for $C$, using
distinct colors absent from the edges from $w$ to $R$. These marks
occupy distinct edges of $C_2$, since otherwise we could insert $w$.

Take two adjacent vertices $u_1,u_2$ on $C_1$. At each, choose $d-q+1$
edges to $C_2$ of distinct colors absent from its edges into $C_1$ and
mark their other ends in the same way. This is possible since the
vertices of $C_1$ have no neighbors outside $S$. On a given edge of $C_2$,
opposite signs from $u_1,u_2$ would close a properly colored cycle on $S$
using $C_1\setminus u_1u_2$. Consequently at most two marks in total from $u_1,u_2$
occupy any edge, even if a single supplier uses both signs there.
Nor can a mark from $u_1$ or $u_2$ oppose a mark from $w$, since we
could then traverse $C_1$, then $C_2$ with the occupied edge deleted,
then $R$. Thus every mark from $u_1,u_2$ on an edge occupied by $w$
agrees with the mark of $w$. The other $v(C_2)-(d-\rho+1)$ edges take
at most two marks each. On average, $u_1,u_2$ therefore share at least
\[
 d-q+1-\bigl(v(C_2)-(d-\rho+1)\bigr)=d-t-\rho+2
\]
marks with $w$. Choose $u_1$ attaining at least this average.

Let $A,B,I$ be the sets on $C_2$ defined by the marks of $w$. Let $W$
consist of the ends in $(A\cup B)\setminus I$ defined by marks
shared by $u_1$ and $w$. Each vertex of $I$ accounts for at most two
shared marks, so
\[
 d-t-\rho+2\le |W|+2|I|.
\]
For $x\in W$ traverse $C_1$ ending at $u_1$, then use the shared mark
to traverse $C_2$ ending at $x$. We obtain a longest path on $S$.
Starting instead with $R$ and entering $C_2$ from $w$ gives the same
terminal color at $x$. Every edge from $x$ to $C_1$ has this color,
since otherwise we could extend the latter path by all of $C_1$.
Since the first path gives at least $d$ colors from $x$ into $S$,
at least $d$ occur on edges from $x$ into $C_2$.
Choose $N_x\subseteq V(C_2)$ as before, including both cycle neighbors.

We give an omission count which we shall use again in
Section~\ref{path}. Count one omission per pair in $W$ and per pair
between $W$ and $I$, always from a row of $W$. The diagonal covers
up to $|W|$ exceptions. For a consecutive pair in $A$ charge the
exception to its second vertex, which bears a plus. In $B$ use the
first vertex, which bears a minus. Each charged vertex lies in $W$
since $I$ is unmarked, and its sign determines the pair. For
nonconsecutive pairs in $W$ of the same sign, Claim~\ref{same}
applies to the marks of $w$, since no properly colored cycle
covers $V(C_2)\cup\{w\}$.

Up to reversal, the remaining pairs have $x\in W\cap A$ and
$y\in (W\cup I)\cap B$. Suppose first they are nonconsecutive
and $y\in N_x$. Traverse $C_1$ ending at $u_1$ and follow
$u_1\,x^+\overrightarrow{C_2} y^-\,w$, using the shared plus at $x^+$.
If $y\in I$, continue along $w\,y^+\overrightarrow{C_2} x\,y$.
The two marked colors at $w$ differ and $xy$ avoids both cycle
colors at $x$, giving a path on $m+1$ vertices. If $y\in W$ and
$x\in N_y$, then $xy$ closes $y\overrightarrow{C_2} x$ to a properly
colored cycle. Any mark of $w$ on this arc allows us to enter the
cycle from $w$ and traverse it in a compatible direction, again
giving $m+1$ vertices.

Thus each remaining exception goes from $y\in W\cap B$ to
$x\in W\cap A$ along an unmarked arc. This includes consecutive pairs in $W$ of opposite signs, as the order $x,y$ is impossible and a
mark at $y$ or $x$ in the order $y,x$ would put one of them in
$I$ or allow insertion of $w$. No internal vertex of the arc lies
in $A\cup B$, since it would require a mark on the arc. Charge
the exception to the unmarked vertex $x$, which determines $y$
as its predecessor in the cyclic order of $A\cup B$. Thus no
vertex is charged twice. Each row has $v(C_2)-d=t-q$ omissions, so
\[
 |W|(t-q)\ge\binom{|W|}{2}+|W|\,|I|.
\]
If $W\ne\varnothing$, this yields $|W|+2|I|\le 2(t-q)+1$.
Suppose $W=\varnothing$. Since $d-t-\rho+2\ge2$, some shared mark
defines a vertex $x\in I$. Reversing $C_2$ if necessary, let this be
the plus at $x^+$. Then $w$ also supplies a minus at $x^-$.
We can traverse $C_1$ ending at $u_1$, follow
$u_1\,x^+\overrightarrow{C_2} x^-\,w$ and traverse $R$ backwards.
Hence $m-1+\rho\le m$, so $\rho=1$. Now $w$ marks $d$
positions of $C_2$, giving $|I|\le v(C_2)-d=t-q$.
In either case
\[
 d-t-\rho+2\le |W|+2|I|\le 2(t-q)+1,
\]
which gives the asserted bound on $q$.
\end{proof}

\section{Proof of Theorem~\ref{improved}}\label{path}

\begin{proof}
\renewcommand{\qedsymbol}{$\blacksquare$}
Suppose to the contrary that the statement is fail. Choose $C$ and $Q$ as in
Section~\ref{pre}. Thus $m=d+t<n$, $2t\le d$ and $p=v(C)$ is maximum
subject to $v(C)+v(Q)=m$.

Suppose first that $h=0$, so $p=m-1$. A vertex outside $C$ with neighbors
both on and off $C$ has two edges of different colors, one to
each set, since $d\ge2$. Traversing them towards $C$ and then
going round $C$ would give a longer path. By connectedness, every
vertex outside $C$ therefore has all its neighbors on $C$.
Take two distinct vertices $a,v$ outside $C$, which exist since
$m<n$. From each choose $d$ marks as in Section~\ref{pre}.
Call a mark \emph{private} if only one of $a,v$ supplies it, and
\emph{shared} otherwise. Choose the signs so as to minimize the size
of the union of the two sets of marks. If opposite signs occur at
one position, neither can be changed to the other. Hence the two
colors there are distinct. A minus immediately followed by a plus
would let us insert a single supplier into $C$ or traverse all of $C$
between distinct suppliers. Both are impossible. Write $s$ for the
number of private marks of each supplier, so that there are $d+s$
marks in the union.

Using the union of the two sets of marks supplied by $a$
and $v$, define
$A,B,U$ and $I$ for the union as before. Put
$X=A\setminus B$, $Y=B\setminus A$ and $W=X\cup Y$. A vertex of
$A$ cannot carry a minus, nor one of $B$ a plus, so $I$ is unmarked.
Claim~\ref{same} still holds. Indeed, if the color restriction
fails for $x,y\in A$ with distinct suppliers at $x^+,y^+$, naming
the suppliers suitably gives the properly colored path
$a\,x^+\fw y\,x\bw y^+\,v$ on $p+2$ vertices. Reversing $C$
gives the restriction for $B$. In particular
$I$ is independent. Since each supplier marks $d$ positions and
leaves $I$ unmarked, $|I|\le p-d=t-1$. As each vertex of $I$ is
defined by two marks and $d\ge2t$, we have
\[
 |W|=d+s-2|I|\ge s+2+2(t-1-|I|).
\]

For each $x\in W$ fix a supplier of its defining mark and choose
$N_x$ from the vertices of $C$ together with that supplier, using
the priority rule of Section~\ref{pre}.
If the mark is shared, we can reach $x$ with the same terminal
color starting from either supplier. Hence each edge from $x$
to a supplier has that color, by starting at the other supplier.
Thus only the $2s$ private marks can give rows with a representative
outside $C$.
Moreover, if the chosen supplier also marks $x$, its edge to $x$
must have a cycle color at $x$. Otherwise the two marked edges
would allow us to insert the supplier between $x$ and the position
defining it. Each supplier leaves only $p-d-|I|=t-1-|I|$ positions
outside $I$ unmarked. Each row has $p-d=t-1$ omissions on $C$,
with one more if it represents its supplier. Thus the total number
of omissions on $C$ in these rows is at most
\begin{equation}\label{zeroabove}
 |W|(t-1)+2\min\{s,t-1-|I|\}.
\end{equation}

Apply the count in the proof of Lemma~\ref{small} to $C$.
The diagonal again covers the consecutive pairs and the pairs
on unmarked arcs. For the other pairs the only change concerns
$x\in X$, $y\in B$ with $y\in N_x$ and $x,y$ nonconsecutive.
If the plus at $x^+$ and minus at $y^-$ admit distinct suppliers,
traverse $x^+\fw y^-$ between them. Even if $x^+=y^-$ the two
colors differ. We may reverse this path to end at either supplier.
For $y\in I$, end at a supplier of the plus at $y^+$ and append
$y^+\fw x\,y$. The two marked colors at this supplier differ, and $xy$
avoids both cycle colors at $x$. For $y\in Y$ with $x\in N_y$, use a supplier
of any mark on $y\fw x$ to enter the cycle closed by $xy$ and
traverse it in a compatible direction.
Either continuation gives $p+2$ vertices. Reversing $C$ handles
rows in $Y$.

Each additional exception therefore uses two private marks of
opposite signs from one supplier. They determine the pair, even if one vertex is in $I$. Thus
the two suppliers give at most $2(s/2)^2$ exceptions. By
\eqref{zeroabove},
\[
 |W|(t-1)+2\min\{s,t-1-|I|\}
 \ge \binom{|W|}{2}+|W|\,|I|-s^2/2.
\]
As $|W|=d+s-2|I|\ge s+2+2(t-1-|I|)$, doubling and rearranging gives
\[
 |W|(s+1)\le s^2+4\min\{s,t-1-|I|\}
 \le s^2+2s+2(t-1-|I|)\le s^2+s+|W|-2.
\]
This contradicts $|W|\ge s+2$, so $h\ge1$.

\medskip
\noindent\emph{Mixed pairs.}
Write $a=y_1$ and $v=y_{h+1}$ for the ends of $Q$ and put
$\ell=t-h\ge2$. Choose $d'=d-h$ marks at each end as in
Section~\ref{pre}, again minimizing the size of their union.
Each end supplies the same number $s$ of private marks. As in the
case $h=0$, opposite signs at one position use distinct colors.
Since the $d'+s$ marks occupy distinct edges of $C$, we have
$s\le p-d'=t-1$.

Use $A,B,U,I$ for this union. If the two marks defining a vertex
of $I$ could be supplied by distinct ends, we could replace the
vertex by $Q$ in $C$. The omitted vertex would still be attached,
contrary to the choice of $p$. Thus both marks are private to the
same end. Let $i$ and $j$ count the vertices of $I$ defined by $a$
and $v$, respectively. Reverse $Q$ if necessary so that $i\ge j$.
Then
\[
 |I|=i+j,\qquad |U|=d'+s-|I|,\qquad 2j\le2i\le s.
\]
Put $b=s-|I|$, so $|U|=d'+b$. Exactly $s-i$ vertices are defined
only by $a$, and $s-j$ only by $v$.

Choose the representatives $N_x$ for each $x\in U$ as before.
Call a pair of nonconsecutive vertices $x,y\in U$ \emph{mutual}
if $y\in N_x$ and $x\in N_y$. By Claim~\ref{same}, it has one
end in $X=A\setminus B$ and the other in $Y=B\setminus A$.
A mutual pair $x\in X,y\in Y$ is \emph{mixed} if the marks at $x^+$
and $y^-$ can be supplied by distinct ends of $Q$. Denote the number
of mixed pairs by $g$.

To bound $g$ from below, we first show that
\begin{equation}\label{contacts}
 \sum_{x\in U}|N_x\cap V(Q)|\le h(s-j)+2b .
\end{equation}
For a mark at $z$ from $v$ defining $x$, charge each $y_r\in N_x$,
$r\le h$, to $y_ry_{r+1}$ by \eqref{tail}. If $v\in N_x$ then
$c(xv)=c(zv)$, for otherwise we could replace $xz$ by $xvz$
in $C$, since $xv$ avoids both cycle colors at $x$. Reverse these
rules for $a$. A shared mark thus gives no
representative on $Q$, since at an internal vertex the path colors
differ, and at an end the marked color avoids the path color. Two marks from one end defining the same vertex
exclude that end, since their colors differ. Hence at most
$(s-2i)+(s-2j)=2b$ incidences remain uncharged. By the star
property no edge receives charges at both ends. Its charges therefore
come from rows defined exclusively by one supplier, at most
$\max\{s-i,s-j\}=s-j$ rows. This proves \eqref{contacts}.

Let $\theta$ denote the number of omissions from $U$ to
$V(C)\setminus U$.
Let $\xi$ denote the number of nonconsecutive pairs in $U$
with at least one vertex outside $I$ for which neither vertex
represents the other.
Count one omission per nonconsecutive pair, with one extra
for pairs in $I$ and the $\xi$ pairs, and one fewer for mutual pairs.
Each nonmixed mutual pair uses opposite private marks from one end
defining vertices outside $I$, giving at most $(s-2i)^2/4$ pairs
from $a$ and $(s-2j)^2/4$ from $v$. The $|U|$ diagonal omissions
offset the at most $|U|$ consecutive pairs. Including the columns
of $V(C)\setminus U$ and $V(Q)$ and using \eqref{contacts}, we get
\begin{align*}
 t|U|\ge{}&\binom{|U|}{2}+\binom{|I|}{2}+\xi-g-\frac{(s-2i)^2+(s-2j)^2}{4}\\
        &{}+\theta+(h+1)|U|-h(s-j)-2b .
\end{align*}

Write $\lambda=s-2i$ for the number of private marks from $a$ defining
vertices outside $I$. Substituting $|U|=d-h+b$, $b=\lambda+i-j$ and
$|I|=i+j$, we obtain
\begin{align}
 2(g-\xi-\theta)&\ge h\ell+2t-h+h(t-2i)+(2\ell-4)(i-j)\notag\\
 &\hspace{13mm}{}+(4i-2)j+(2\ell-3)\lambda .\label{exactbound}
\end{align}
The discarded term $(d-2t)(d+2b+1)$ is at least $d-2t$.
As $t-2i\ge1$, $\ell\ge2$ and $(4i-2)j\ge0$, we have
$2g\ge d+h\ell$, so a mixed pair exists.

Write $[z,z']$ for the forward arc $z\fw z'$, with parentheses
indicating omitted endpoints. Each mixed pair
$x\in X,y\in Y$ partitions $S$ into two properly colored cycles.
One is $[y,x]$ closed by $xy$, and the other consists of $(x,y)$
joined by $Q$. The chord avoids both cycle colors at both ends.
If $x^+=y^-$, the marks use distinct colors there by minimality
of the union, so even in this case the second cycle is properly
colored. Denote the smaller cycle by $C_1$ and the larger by $C_2$.
We call the pair \emph{closed} when $C_1$ uses $[y,x]$, and \emph{open} otherwise.

Apply Lemma~\ref{small} to $S=V(C)\cup V(Q)$, with $\rho,Z$ as there.
The lemma gives $V(C_1)\subseteq Z$ and, since $d\ge2t$,
\begin{equation}\label{window}
 \max\{3,h+1,\rho\}\le v(C_1)\le q_*:=\left\lfloor(t+\rho-1)/2\right\rfloor
 \le t-1.
\end{equation}
Indeed, $\rho\le v(C_1)\le(t+\rho-1)/2$ gives $\rho\le t-1$. If $v(C_1)<h+1$,
then $v(C_2)>p$. A joining edge from $C_1$ to $C_2$ lets us open $C_1$
at its endpoint in a compatible direction, giving a path attached
to $C_2$ and contradicting maximality of $p$.

If $\ell=2$, then \eqref{window} forces $v(C_1)=t-1=h+1$.
Thus every mixed pair is closed, since an open pair has at least
one vertex of $C$ on $C_1$ besides $Q$. The arc $[y,x]$ has fixed
length $h$, so each vertex has at most one partner. This gives
$d+2h\le2g\le |U|-|I|=d-h+s-2|I|\le d+1$, a contradiction.
Hence $\ell\ge3$.

As in Lemma~\ref{small}, let $R$ be an attached path of order $\rho$
outside $S$ ending at $w$. Choose $d-\rho+1$ neighbors of $w$ in $S$
in distinct colors absent from its edges into $R$. At least
$d-\rho-h\ge2$ lie on $C$. Traversing $R$ and then $C$ gives
$\rho+p\le m$, so $\rho\le h+1$. From a chosen $y_r$ we can continue
along $Q$ in a compatible direction to an end and enter $C$ by
a mark, entering directly if $y_r$ is an end since $d'\ge2$.
The two possible orders are $\rho+r+p$ and $\rho+h+2-r+p$.
Since the order is at most $m$, either $r\le h+1-\rho$ or $r\ge \rho+1$.
Thus no $y_r$ with $h+2-\rho\le r\le \rho$ is chosen, excluding at least
$(2\rho-h-1)_+$ vertices of $Q$.

Set aside the mixed pairs with $x^+=y^-$. All are open, since
a closed pair would give $v(C_1)=p-1>q_*$ in \eqref{window}.
There are at most $\lambda$ such pairs. Indeed, the two opposite marks at $x^+=y^-$
are private and define vertices outside $I$, so one of them is
among the $\lambda$ marks from $a$ and determines the pair.
Call the remaining mixed pairs \emph{retained}. Let $\eta=1$ if
some retained pair is open, and $\eta=0$ otherwise. For a closed
pair the length of $[y,x]$ lies between $\max\{2,h\}$ and $q_*-1$.
For a retained open pair the length of $[x,y]$ lies between $3$ and
$q_*-h$, since $C_1$ consists of $(x,y)$ and $Q$. Hence each vertex
has at most
\[
 \nu=q_*-\max\{h,2\}+\eta(q_*-h-2)
\]
retained partners. If $\eta=1$, then $q_*\ge h+3$ and $\rho\le h+1$
imply $\ell\ge6$.

\medskip
\noindent\emph{Common marks.}
Let $T$ be the union of $V(C_1)\cap V(C)$ over retained pairs, and put $r=|T\setminus U|$. We have $T\subseteq Z$, and if $\eta=1$
then $V(Q)\subseteq Z$ too. Mark the chosen neighbors of $w$ on $C$,
giving each one sign, preferring a sign defining a vertex in $T$
whenever possible. Opposite signs on one cycle edge from $w$ would
insert $w$ into $C$, with $Q$ still attached, giving a longer path.
Opposite signs on one edge from $w$ and a supplier would allow a
traversal of $R,C,Q$ in this order. Hence each occupied cycle edge
has a single sign, which determines the mark.

Call a mark \emph{common} if $w$ and at least one of $a,v$ supply
it. Let $F$ consist of the vertices outside $T$ defined by common
marks, and put $f=|F|$.
We show that
\begin{equation}\label{fb}
 f\ge
 \begin{cases}
 \max\{t-\rho-h+1,t+\rho-2h\} &\text{if }\eta=0,\\
 t-\rho+2 &\text{if }\eta=1 .
 \end{cases}
\end{equation}
Each end of $Q$ leaves $p-d'=t-1$ edges of $C$ unoccupied.
Form the $2(t-1)$ pairs $(\alpha,e')$ in which $\alpha\in\{a,v\}$
leaves the edge $e'$ unoccupied.
For each vertex of $F$ keep one common mark. We assign two
such pairs to every other mark of $w$, without reuse.
A noncommon mark uses both pairs at its edge. If two common
marks define the same vertex of $F$, they are private among $a,v$
since the vertex lies in $I$. Assign to the discarded mark the
unique pair at each of these two edges.

Consider a remaining common mark, say a plus at $x^+$ defining
$x\in T$. Since $x^+$ meets $w$, $x$ ends a maximal run of $T$.
An open interval ending there would put a minus at $x$, impossible
for $x\in A$. Hence $x$ ends a closed interval $[y,x]$. Choose
distinct suppliers $\alpha,\beta$ at $x^+,y^-$ respectively.
No position of $[y,x]$ has a mark from $\alpha$. Otherwise follow
$R$, then $[x^+,y^-]$ and $Q$ from $\beta$ to $\alpha$, and use
that mark to traverse the smaller cycle, contradicting maximality
of $m$. Assign the pairs for $\alpha$ at the last two edges
of $[y,x]$. Reverse for a minus. All these edges lie inside $T$,
so none carries a mark from $w$.

Only the two ends of the same run can use a common edge.
If one closed interval covers the run, use it for both ends with
the same assignment of distinct suppliers. Otherwise overlap
requires a run $z_1z_2z_3z_4$ with intervals $[z_1,z_3]$ and
$[z_2,z_4]$. Neither supplier occupies $z_2z_3$, since $z_3\in X$
excludes a minus at $z_2$ and $z_2\in Y$ a plus at $z_3$.
Assign its two pairs one to each end.

Thus $f$ is at least the number of chosen neighbors on $C$
minus $t-1$. For $\eta=0$ this gives
\[
 f\ge d-\rho-h+(2\rho-h-1)_+-(t-1)
 \ge \max\{t-\rho-h+1,t+\rho-2h\}.
\]
For $\eta=1$, $V(Q)\subseteq Z$, so all $d-\rho+1$ neighbors
lie on $C$ and $f\ge d-\rho+1-(t-1)\ge t-\rho+2$, proving \eqref{fb}.

For each $x\in F$ fix a common mark defining $x$ and a supplier
$\alpha\in\{a,v\}$ of that mark. For a given $x$ reverse $C$ if necessary
so that the mark is a plus at $x^+$. Then $\alpha\notin N_x$. Otherwise
$c(x\alpha)=c(x^+\alpha)$ by the insertion argument in
\eqref{contacts}. We could follow $R$ by $x^+\fw x$ and then by $Q$
starting at $\alpha$, giving a longer path.

We claim that
\begin{equation}\label{rowT}
 N_x\cap T\subseteq\{x^-\},\qquad N_x\cap(T\setminus U)=\varnothing .
\end{equation}
For $z\in T$ choose a retained pair whose smaller cycle $C_1$ contains
$z$. Both $x$ and $x^+$ lie on $C_2$, since $x\notin T$ and $x^+$
meets $w$. By construction, every edge of $C$ with both ends
in $C_2$ belongs to $C_2$. Follow $R$ by the path $C_2\setminus xx^+$ from $x^+$ to $x$.
If its first edge is $x^+x^{++}$, the join is proper by the plus
at $x^+$. Otherwise $x^{++}\in T$, so a minus at $x^+$ would have
been preferred. Thus $c(wx^+)=\cm(x^+)$, which differs from the
first color of the path since $C_2$ is properly colored.

If $x^-$ remains the predecessor at $x$, every $xz$ with $z\in N_x$
and $z\in V(C_1)$ avoids the last color and lets us traverse $C_1$.
If the predecessor changes, $x^-\in V(C_1)$. For an open pair the
first vertex after $(x',y')$ is $y'\in Y$, impossible since $x\in A$.
For a closed pair, $x^-$ is the right endpoint of the closed interval,
so $x^-\in X$, and the new last edge comes from an end of $Q$.
The color of this edge is represented in $N_x$ by a cycle neighbor
or an end of $Q$. Only $x^-$ among these lies in $C_1$. Thus any
$z\in N_x\cap V(C_1)$ other than $x^-$ again gives a path on $m+\rho$
vertices. This proves \eqref{rowT}, since in the exceptional case
$x^-\in X\subseteq U$. For a minus the only possible exception is
$x^+\in Y$. Thus each row of $F$ omits all $r$ vertices of $T\setminus U$,
giving
\begin{equation}\label{Pbound}
 \theta\ge fr.
\end{equation}

A mutual pair $x\in X,y\in Y$ in $F$ has no internal vertex of
$F$ on $[y,x]$. Indeed the two fixed marks at $x^+$ and $y^-$
are distinct in position since both come from $w$. If an internal
vertex $z$ has a fixed plus, start with $Q$ ending at a supplier
of the plus at $x^+$ and continue along
\[
 x^+\fw y^-\,w\,z^+\fw x\,y\fw z.
\]
The two marked colors at $w$ differ. If $z^+=x$, the edge $wx$
has the terminal color at $x$ of a longest path on $S$, so the
chord $xy$ is still compatible. Thus we obtain a path on $m+1$
vertices. Reversal handles a minus.

Consequently every pair in $F$ that is consecutive on $C$ or
mutual consists of successive members of $F$ in cyclic order.
There are at most $f$ such pairs. Count the diagonal, the pairs in $F$, the
omission of the fixed supplier, and the omissions in $T$. We obtain
\[
 ft\ge f+\binom f2-f+f+f(|T|-1),\qquad 2|T|\le2t-f+1,
\]
where division by $f$ is valid. Indeed, \eqref{window} gives
$t+\rho\ge2h+3$ and $\rho\le t-1$. Thus \eqref{fb} gives
$f\ge3$ in both cases.

We bound $g$ from above by shifting the ends of each retained
pair one step towards each other. We claim that
\begin{equation}\label{nest}
 g\le \xi+(2+\eta)|T|+\eta r+\nu(r+\lambda)+\lambda.
\end{equation}
For each retained pair $x\in X,y\in Y$ consider $x^+$ and $y^-$.
We have $x^+\notin B$, since $x$ cannot bear a minus. Similarly
$y^-\notin A$. Pairs with at least one shifted vertex in $T\setminus U$
number at most $\nu(r+\lambda)$. In fact, each position occurs in at
most $\nu$ pairs in each role. Occurring in both roles requires two
opposite marks at that position defining vertices outside $I$, so
at most $\lambda$ positions can occur in both.

Call a retained pair nested if there are retained pairs $xy_0,x_1y$
such that
\[
 y_0\in[x^+,y^{--}],\qquad x_1\in[x^{++},y^-].
\]
No order between $x_1$ and $y_0$ is required. If a nested pair
has both shifted vertices in $U$, then $x^+\in X$, $y^-\in Y$
and $x^+y^-$ is absent. To prove this, suppose the edge exists.
Choose suppliers for the minuses at $y_0^-$ and $y^{--}$, the latter
defining $y^-$. Let $Q'$ be $Q$ from the first supplier to the second,
or the one vertex if they agree. Consider the cyclic order
\[
 y_0^-\,Q'\, y^{--}\bw y_0\, x\bw y^-\,x^+\fw y_0^- .
\]
Since $xy_0$ was retained, $[x,y_0]$ has length at least three.
The three arcs are disjoint and cover $C$, and the two marked
positions are distinct. The minus marks give proper joins to $Q'$,
with distinct colors at the supplier when $v(Q')=1$. The chord
$xy_0$ avoids both cycle colors at either end. If $y_0=y^{--}$,
the chord $y_0x$ avoids the color from the supplier by the choice of
$N_{y_0}$. Thus unless $c(x^+y^-)$ equals $\cp(x^+)$ or $\cp(y^-)$
we obtain a forbidden cycle on $C$ and one supplier or on all of $S$.
Reversing the orientation and using $x_1$ likewise forces equality
with $\cm(x^+)$ or $\cm(y^-)$. These equalities must occur at different
ends, contrary to the star property. The shifted vertices are
nonconsecutive. An edge of $C$ from $X$ to $Y$ would receive opposite
signs, and the other arc contains $x,y$. Hence the shifted pair
contributes to $\xi$. Its member in $X$ determines $x$ and its member
in $Y$ determines $y$.

For fixed $x$ there are at most two retained partners $y$ failing
the first nesting condition, the first in forward order after $x$
and possibly its successor. The symmetric assertion holds for the
second condition with $y$ fixed. At most $|T|-r$ eligible endpoints
are in $T$. An endpoint outside $T$ requires an open pair, with
$(x,y)$ in a single run of $T$. That run contains a vertex outside $U$.
Indeed, no vertex of $A$ is followed by one of $B$, so a chain
in $U$ starting in $X$ could never reach $Y$. Each such run
contributes at most its two outside neighbors.
This bounds the number of nonnested pairs by $2(|T|-r+2\eta r)$.

It remains to consider nested pairs with a shifted vertex outside
$T$. Such a pair must be closed. Suppose $x^+\notin T$. Then $x$
is the right end of the run containing $[y,x]$, so it is determined
by $y$. The witness $x_1y$ cannot be closed, since $[y,x_1]$ would
contain $x^+$. Thus $\eta=1$. Charge this pair to $y\in Y\cap T$.
Symmetrically if $y^-\notin T$ we can charge to $x\in X\cap T$.
There are at most $\eta(|T|-r)$ such pairs in total. Since
$2(|T|-r+2\eta r)+\eta(|T|-r)\le (2+\eta)|T|+\eta r$, adding the at most
$\lambda$ pairs set aside proves \eqref{nest}.

Since $\rho\le h+1$, we have $q_*\le h+\lfloor\ell/2\rfloor$ and
\[
 \nu\le(1+\eta)\lfloor\ell/2\rfloor-2\eta-(2-h)_+
       \le\ell-2-(2-h)_+
\]
by $\ell\ge3$. For $\eta=0$, \eqref{fb} gives
$f\ge t+\rho-2h\ge2(q_*-h)+1\ge2\nu+1$. For $\eta=1$ it gives
$f\ge t-\rho+2\ge\ell+1$. Thus $(\nu+\eta)r\le fr\le \theta$ by
\eqref{Pbound}. After we subtract $2(\nu+1)\lambda$ in \eqref{exactbound},
the coefficient of $\lambda$ is at least $-1$, and at least $1$
when $h=1$. Moreover
$(2\ell-4)(i-j)+(4i-2)j\ge2i$ since $\ell\ge3$ and $i\ge j$.
Now $h(t-2i)+2i=t+(h-1)(t-2i)$, and for $h\ge2$ the last term
is at least $\lambda$ since $2i+\lambda=s\le t-1$. Thus by \eqref{nest},
\[
 h\ell+3t-h\le 2(g-\xi-\theta)-2(\nu+1)\lambda\le2(2+\eta)|T|.
\]

When $\eta=0$, adding the two lower bounds in \eqref{fb} gives
$2f\ge2t-3h+1$. Thus $4|T|\le4t-2f+2\le2t+3h+1$,
a contradiction since $h(\ell-4)+t-1=h(\ell-3)+\ell-1>0$.
When $\eta=1$, we have $6|T|\le6t-3f+3\le3t+3h$ as $f\ge\ell+1$.
This gives $h\ell\le4h$, contrary to $\ell\ge6$. This proves Theorem~\ref{improved}.
\end{proof}

\section{Proof of Theorem~\ref{ham}}\label{cycle}

\begin{lemma}\label{almost}
Every edge-colored graph of order $n\ge3$ and minimum color degree
$d\ge2n/3$ has a properly colored cycle of order at least $n-1$.
\end{lemma}

\begin{proof}
Suppose there is no properly colored Hamilton cycle. Choose $C,Q$
as in Section~\ref{pre}. By Theorem~\ref{improved}, $m=n=d+t$, so
$d\ge2t$ and we can choose $N_x$ at every $x$ on $C$. Suppose
$h\ge1$. Use both ends of $Q$ and the notation of
Section~\ref{path} through \eqref{contacts}. That argument only
needs the maximality of $p$ and the absence of a properly colored
cycle on $S$.

Put $r=t-1-s\ge0$ and $q=\sum_{x\in U}|N_x\cap V(Q)|$.
In \eqref{contacts} at most $b+r$ edges of $Q$ need the bound
$s-j$ in place of $s-i$. Indeed, if $i>j$, take $x\in I$
defined by $a$. As $I$ is independent, at least $d-(p-|I|)=h-b-r$
members of $N_x$ lie on $Q$. They charge distinct edges since
$a\notin N_x$, and on these edges the star property excludes charges
from $v$. Averaging $q\le h(s-j)+2b$ with
$q\le h(s-i)+2b+(i-j)(b+r)$ and using $i-j\le\min(|I|,b)$ gives
\begin{equation}\label{sharpq}
 2q\le h(2s-|I|)+4b+b(|I|+r).
\end{equation}

For each row $x\in U$ and each edge $zz^+$ of $C$, count how many
of the two conditions in \eqref{tests} are satisfied. Let $T$ be the
sum of these counts. Of the $d|U|-q$ representatives on $C$, the
$2|U|$ cycle neighbors each contribute one to $T$. Each represented
chord $xy$ in row $x$ contributes two unless its color repeats a
cycle color at $y$, in which case it contributes one. This loss uses
the omission $x\notin N_y$ by priority for cycle neighbors.
The $p(t-1)$ off-diagonal omissions in cycle rows include
$|I|(|I|-1)$ within $I$ and $(h+1)|U|-q$ from $U$ to $Q$, all unavailable
for losses. Hence
\begin{equation}\label{TL}
 T\ge 2(d|U|-q)-2|U|-p(t-1)+|I|(|I|-1)+(h+1)|U|-q .
\end{equation}
For each edge $zz^+$ of $C$, call a row $x$
\emph{double} if it satisfies both conditions
in~\eqref{tests} at $zz^+$ and \emph{empty}
if it satisfies neither.
By Claim~\ref{cut}, the total number of double rows,
summed over all edges of $C$, is at most
$2p-|A|-|B|=2p-|U|-|I|$.
If at least
$B_*$ are empty, $T\le p|U|+2p-|U|-|I|-B_*$. Thus \eqref{TL} yields
\begin{equation}\label{master4}
 0\ge (d-t+2h+1)|U|-p(t+1)+|I|^2-3q+B_* .
\end{equation}

Call a pair $x,y\in A$ eligible if their plus marks admit distinct
suppliers. Suppose $y$ satisfies the first condition at $x^-x$ for an eligible
pair. Traverse $Q$
from the supplier at $y^+$ to that at $x^+$ and close it by
\begin{equation}\label{exchange4}
 x^+\fw y\,x^-\bw y^+ .
\end{equation}
When $Q$ is a single vertex the same exchange works for two distinct marked colors.
Indeed, the first condition excludes $y=x^-,x^{--}$. Thus $yx^-$ is a
represented chord, avoiding the cycle colors at $y$ and, when
$y=x^+$, the color of the incoming edge from $Q$ by priority. The first condition ensures compatibility at $x^-$, and the marks
ensure compatibility at the other joins.
For $h\ge1$ the resulting cycle has order $n-1>p$ and $x$ attaches
by $xx^+$, a contradiction. Each eligible pair therefore gives an
empty row. For nonconsecutive vertices order them with $x\notin N_y$
by Claim~\ref{same}, and otherwise take $y=x^+$. In either case
$y$ also fails to satisfy the second condition at $x^-x$. Reverse for $B$.

There are at least $(d'+s)(d'+s-2)/4$ pairs counting both signs,
since $|A|+|B|=d'+s$. An ineligible pair uses private marks of
one sign from one supplier. At least $i$ of the $s$ private marks from $a$
have each sign, giving at most $\binom s2-i(s-i)$
such pairs. Use $j$ for $v$. Discard also the $ij$ eligible pairs
within $I$ for each sign. In all we discard at most
$s(s-1)-b|I|$, since $i(s-i)+j(s-j)-2ij=|I|(s-|I|)$.

For a given sign, the row and the corresponding edge of $C$ determine the pair. A coincidence
between signs needs a row of $I$ at $zz^+$ with $z\in B\setminus I$
and $z^+\in A\setminus I$, as we discarded pairs within $I$.
Both positions are unmarked, since a mark at either puts the other
in $I$. Such edges are disjoint, and one supplier alone leaves
just $t-1-|I|$ positions unmarked outside $I$. Hence we may take
\begin{equation}\label{Bsaving}
 B_*=\frac{(d'+s)(d'+s-2)}4-s(s-1)+b|I|-\frac{|I|(t-1-|I|)}2 .
\end{equation}

Use \eqref{sharpq}, \eqref{Bsaving}, $|U|=d-h+b$ and $p=d+t-h-1$
in \eqref{master4}. The lower bound on the right increases in $d$,
with derivative $2d-2t+h+b+(d-h+s-1)/2>0$. Set $d=2t$, multiply
by four and use $s=|I|+b$, $t=1+|I|+b+r$ to obtain
\begin{align*}
 0\ge\Phi(h)={}&-7h^2+2h(3b+2|I|+6r+7)\\
 &{}+5|I|^2+2b|I|+5b^2+2r(|I|+b)+2|I|-14b-4r .
\end{align*}
But $\Phi$ is concave on $[1,t-1]$, which contains $h$, and
\begin{align*}
 \Phi(1)&=5|I|^2+2b|I|+6|I|+b^2+4(b-1)^2+3+2r(|I|+b+4)>0,\\
 \Phi(t-1)&=(|I|-b)^2+|I|^2+3b^2+16|I|+r(5r+6b+4|I|+10)>0,
\end{align*}
since $|I|+b+r=t-1\ge2$. This contradicts $\Phi(h)\le0$, so $h=0$.
\end{proof}

\begin{proof}[Proof of Theorem~\ref{ham}]
\renewcommand{\qedsymbol}{$\blacksquare$}
Suppose the reduced graph of Section~\ref{pre} has no properly
colored Hamilton cycle. Write $n=d+t$, $p=n-1$ and
$\delta=d-2t\ge0$. We have $t\ge2$, since $t=1$ gives a properly
colored clique. By Lemma~\ref{almost} there is a properly colored
cycle $C$ missing just one vertex $v$. Retain the conventions on
marks and representatives, taking all other notation afresh.

Call an edge from $v$ to $C$ a \emph{spoke}. It is \emph{dual}
if it avoids both cycle colors at its end on $C$, and
\emph{ordinary} otherwise. Any color repeated at $v$ occurs only
on dual spokes by the star property. Read the spoke colors in
cyclic order, skipping non-neighbors of $v$. Choose $C,v$ first
to maximize the number $\tau$ of dual spokes, then to maximize
the number of color changes in this word, and finally to minimize
the number of cycle edges joining spokes of equal color.

A \emph{run} is a maximal constant interval in the word, or the
corresponding interval of $C$ including intervening non-neighbors
of $v$. A \emph{gap} is the interval between successive spokes
of one run. Call the colors of dual spokes \emph{dual} and index them by $i=1,\ldots,r$.
Let $1+s_i$ be the number of runs of color $i$, and let $s=\sum_i s_i$.
Write $h$ for the total number of gaps and $W$ for the number of
non-neighbors of $v$ inside them. Each dual run has one more spoke
than gaps, so $\tau=r+M$, where $M=s+h$.

Give each ordinary spoke its unique sign. In each dual run take a
plus at the first spoke and a minus at the last, both at the same
spoke for a singleton. The occupied edges are distinct, since
opposite signs on an edge would allow insertion of $v$ or point
into a run of one color. None of the $h+W$ edges inside runs is
occupied. Hence
\[
 d+r+2s+h+W\le d_G^c(v)-r+2(r+s)+h+W\le p,\qquad
 \tau\le t-1-s-W .
\]
In particular $r\le d$. Retain all dual spokes and any $d-r$ ordinary
spokes, with the signs just chosen. We retain $d+M$ spokes and $d+r+2s$
marks in all. Runs still refer to the full word.

Label each end in $A,B$ by the color of its defining spoke and put
$U=A\cup B$ and $I=A\cap B$. No dual run meets $U$, since
signs do not point into runs and a sign pointing to a dual spoke
of another color would allow insertion of $v$.
Each $x\in I$ lies between a minus and a plus. A spoke at $x$
would be ordinary, hence unique in color at $v$, allowing
insertion on one side. Thus $I\cap N_G(v)=\varnothing$, and
the labels at $x$ differ since otherwise the flanking spokes
belong to one run.

At each $x$ on $C$ choose $d$ representatives, giving priority to
cycle neighbors and then $v$. No row of $U$ represents $v$ since
its spoke, if any, is ordinary. For rows of one sign with distinct
labels, Claim~\ref{same} and \eqref{cutcycle} apply since the two
colors at $v$ differ. Thus doubles of one sign at a fixed edge
of $C$ all have
the same label.

Form $J$ from $I$ by adding each $x\in A\setminus I$ for which
some $y\in A$ with a different label satisfies the first condition
at $x^-x$, and each $x\in B\setminus I$ for which some $y\in B$ with
a different label satisfies the second condition at $xx^+$. Then $J\cap N_G(v)=\varnothing$. Indeed, a spoke at such
an $x\in A\setminus I$ must be ordinary with sign plus, since
a minus permits insertion at $xx^+$. Retaining it temporarily
puts $x^-\in A$ with a unique label. The first condition implies
$y\notin\{x^-,x^{--}\}$. Since $x$ and $y$ have different labels,
$y\ne x$, so $yx^-$ is a represented chord.
Claim~\ref{same} forces $c(yx^-)=\cm(x^-)$, a contradiction.
Reverse for $B$. For each $x\in J$ we have a properly colored
cycle $C_x$ missing just $x$, by replacing $x$ by $v$ for $x\in I$
and by \eqref{exchange4} or its reverse otherwise.

Put $A'=A\setminus J$, $B'=B\setminus J$ and write
\[
 a'=|A'|,\quad b'=|B'|,\quad b=a'+b',\quad
 g=|J\setminus I|,\quad f=|J|=|I|+g,\quad \ell=t-1-f.
\]
The $d+M$ retained spokes, $W$ internal non-neighbors and $f$
vertices of $J$ occupy disjoint positions. Counting positions
and then marks gives
\[
 \ell\ge M+W,\qquad b=d+r+2s-2|I|-g=2\ell+2+r+2s+g+\delta.
\]
At $I$ call a cycle neighbor dual or ordinary according to its
spoke. For each dual label $i$, count its plus and minus occurrences
in $I$ by $e_i^+,e_i^-$ respectively. Put $e_i=e_i^++e_i^-$.
Thus $\sum_i e_i$ counts incidences of dual neighbors at $I$.

\medskip
\noindent\emph{A lower bound on $T$.}
Define $T$ as in the proof of Lemma~\ref{almost}, with $A'\cup B'$
in place of $U$. As in \eqref{TL}, each of these $b$ rows contributes
$2d-2$ to $T$ before losses, since none represents $v$. If a represented
chord $yz$ in row $y$ contributes only one instead of two, we charge
the loss to the omission $y\notin N_z$. These
omissions are distinct and lie in columns of $A'\cup B'$. We claim
\begin{equation}\label{newlower}
 T\ge (2d-2)b-(p-f)(\ell-1)-(g+\sum_i e_i)\ell-2f-\tau(f+1)+\sum_i e_i+\Sigma.
\end{equation}
Here $\Sigma$ counts the off-diagonal omissions outside the columns
$J\cup\{v\}$ that are not used for losses, excluding rows of vertices
in $I$ with no dual neighbor.

Outside the columns $J\cup\{v\}$ a row $z$ has
$\ell-1+|N_z\cap(J\cup\{v\})|$ off-diagonal omissions if $z\notin J$,
and one more otherwise, by subtracting its representatives there
from $p-f-1$ or $p-f$. Of the rows in $J$, at most $g+\sum_i e_i$ can
give losses. Indeed, if $x\in I$ has no dual neighbor, both its
cycle colors repeat at the opposite ends of the respective edges,
so neither repeats at $x$ by the star property.

At most $\tau$ rows represent $v$. For $x\in J$, each $z$ representing $x$
other than $x^\pm$ gives a dual spoke $xz$ to $C_x$. Indeed,
in \eqref{exchange4} the new chord at $y$ is represented there,
and the spoke at $y^+$ has priority over chords. All other changes at vertices of $C-x$ occur at $x^-$ or $x^+$. For $x\in I$ each dual neighbor
$z$ gives a further dual spoke $xz$, since $vz$ avoids both cycle
colors at $z$. By maximality of $\tau$ this bounds the represented
entries in $J\cup\{v\}$ by $2f+\tau(f+1)-\sum_i e_i$, proving
\eqref{newlower} on subtracting $\Sigma$ from the bound on losses.

For $q\in V(C)\setminus U$, let $\pi_-(q)$, $\pi_+(q)$
and $\pi_0(q)$ denote the numbers of represented chords
$qz$ at $q$ for which $c(qz)$ equals $\cm(z)$, $\cp(z)$
or the color of a dual spoke $vz$, respectively. The three counts are
disjoint. Each chord gives an omission $q\notin N_z$ by priority,
usable for $\Sigma$ since a vertex of $I$ with no dual neighbor
has no spoke and neither cycle color can repeat there.

Each gap of color $i$ contributes to $\Sigma$ at least
\begin{equation}\label{gapsaving}
 |I|-s\quad\text{if it has one edge},\qquad |I|-s-e_i\quad\text{otherwise}.
\end{equation}

Take the first edge $qq^+$ of such a gap. For a
target edge $zz^+$ in an interval between successive spokes both
of colors other than $i$, replace $qq^+,zz^+$ by $qz,q^+z^+$.
The two deleted edges are disjoint, so the new edges are chords. The switch replaces the consecutive color pairs $(i,i)$ and $(a_0,b_0)$
by $(i,a_0)$ and $(i,b_0)$, where $a_0,b_0$ are the bounding colors.
It gains at least one change in the word. If the gap
is a single edge, use all targets with neither endpoint
bearing color $i$. Even when a bounding spoke has color $i$
the number of changes cannot drop, and in case of equality we
remove an edge joining equal spokes without adding one. Hence
by our choice of $C$ the new cycle is improperly colored or loses a dual spoke.

At most $2(t-1)$ targets fail one of $z\in N_q$, $z^+\in N_{q^+}$,
since each row has $t-1$ off-diagonal omissions.
Otherwise the joins at $q,q^+$ are proper, and a conflict at
$z,z^+$ uses $\pi_-(q)$ or $\pi_+(q^+)$. For a proper switch $z$
cannot bear a dual spoke, or we could replace $qz$ by $qvz$
since the spokes have different colors. Likewise for $z^+$ if
$q^+$ bears a spoke. The color $i$ repeats at $v$, so its spokes
remain dual by the star property. The only possible loss is
therefore at $z^+$ when $q^+$ is an internal non-neighbor,
giving $\pi_0(q^+)$.

The full word gives at least $d+M$ intervals. At most $1+s_i+h$
start in color $i$
and $1+s_i$ others end in it. At least $|I|-e_i$ vertices of $I$
lie inside the remaining intervals, each giving an extra edge.
Subtracting the failed representative choices leaves at least
\[
 d+M-(1+s_i+h)-(1+s_i)+|I|-e_i-2(t-1)
 =\delta+|I|+s-2s_i-e_i\ge |I|-s-e_i
\]
omissions. For a one-edge gap, exclude just the edges leaving
spokes of color $i$ and those entering each block of consecutive
such spokes. There are at most $1+s_i+W$ blocks, since each break
within a run uses a non-neighbor. We obtain at least
\[
 p-(1+s_i+h)-(1+s_i+W)-2(t-1)
 =\delta+|I|+g+\ell-h-W-2s_i\ge |I|-s
\]
by $\ell\ge M+W$. Distinct targets use distinct entries, and
adjacent gaps sharing a spoke use opposite signs there. Only
internal non-neighbors use $\pi_0$. This proves \eqref{gapsaving}
and leaves $\pi_+(q)$, $\pi_-(q')$ and the $\pi_0$ counts at both ends
of every run $q\fw q'$ available.

\medskip
\noindent\emph{Double and empty rows.}
At each edge $zz^+$ of $C$ order the rows along $z^+\fw z$. Summing
over all edges of $C$, $T-pb$ is the number of doubles less the number of empty rows. None of $z,z^+,z^-,z^{++}$ can be double.
The plus rows $A'$ and minus rows $B'$ contain at most $1+s_i-e_i^+$
and $1+s_i-e_i^-$ rows of label $i$, respectively. Each pair of
plus rows of different labels gives an empty row as in
Lemma~\ref{almost}. Order the pair $x,y$ so that $y$ does not satisfy
the second condition at $x^-x$. Since $x\notin J$, $y$ does not
satisfy the first condition there either.
Reverse for minus rows. The row and the corresponding edge of $C$ determine the pair,
$A',B'$ are disjoint and only dual labels recur. Thus the number
of empty rows is at least
\begin{equation}\label{emptycount}
 \binom {a'}2+\binom{b'}2-\sum_{i,\,\sigma\in\{+,-\}}\binom{1+s_i-e_i^\sigma}2.
\end{equation}
These empty rows occur at edges $zz^+$ with $z^+\in A'$ for plus and $z\in B'$ for minus.

Allow one double per sign at every edge $zz^+$ of $C$, excluding the plus allowance if $z\in A$ and the minus allowance if $z^+\in B$.
We call these edges  \emph{anchored}, with the label of $z$ in $A$
or of $z^+$ in $B$, respectively. The $d+r+2s$ anchored edges are distinct since no edge has opposite signs.
At $j^-j$ with $j\in I$ and $j^-$ ordinary we also exclude the
plus allowance. Indeed, no minus double is possible since the
minus label of $j$ is unique. A plus double must have the plus
label of $j$, since otherwise Claim~\ref{same} forces its edge
to $j$ to have color $\cm(j)$, which already repeats at $j^-$.
Thus there are at most $1+s_i-e_i^+$ such doubles if the plus label
is a dual color $i$, and none otherwise. Reverse at $jj^+$ when
$j^+$ is ordinary. The vertices of $I$ have $2|I|$ cycle neighbours, counted
with multiplicity, of which $\sum_i e_i$ are dual and $2|I|-\sum_i e_i$
are ordinary.
These $2|I|-\sum_i e_i$ edges are distinct since no two
vertices of $I$ are consecutive. The remaining allowances and
all doubles at these $2|I|-\sum_i e_i$ edges total at most
\begin{equation}\label{allow}
 2p-d-r-2s-2|I|+\sum_i e_i+\sum_{i,\,\sigma\in\{+,-\}} e_i^\sigma(1+s_i-e_i^\sigma).
\end{equation}

On each remaining edge of $C$ allow a further $s_i$ doubles of label $i$
between the two signs. Put
\[
 D_i^\pm=\min(e_i^\pm,s_i),\quad D^\pm=\sum_i D_i^\pm,\quad
 F_i=e_i-D_i^+-D_i^-,\qquad \kappa=\sum_i(2-F_i).
\]
Thus $F_i$ counts the signs for which all $1+s_i$ ends of label
$i$ lie in $I$. The plus doubles of label $i$ in excess of one
number at most $s_i-D_i^+$, and similarly for minus. At a plus
anchor, Claim~\ref{same} permits plus doubles only of the anchor
label. If that label is $i$ there are at most $s_i$ such doubles,
as the anchor itself is unavailable. Otherwise only minus doubles
of label $i$ are possible, so we save $D_i^-$ of the $s_i$.
All $a'$ edges of $C$ anchored by $A'$ remain and at most $1+s_i$ have
label $i$. Including the reversed estimate, the further allowances
total at most
\begin{equation}\label{extra}
 s(p-2|I|+\sum_i e_i)-\sum_i[D_i^+(b'-1-s_i)+D_i^-(a'-1-s_i)].
\end{equation}

We combine unused allowances with the omissions in \eqref{gapsaving}.
At the last edge of a gap of color $i$, any plus double has label
$i$ by Claim~\ref{same}, using a plus at the last spoke. Reverse
at the first edge. Hence $F_i$ single allowances go unused on
these edges. At each of them, the two signs together use at most
$2s_i-D_i^+-D_i^-$ further allowances of label $i$. Thus at least
$(D_i^++D_i^--s_i)_+$ of its $s_i$ are unused. These edges are
unanchored and internal to just one gap. For a longer gap count the $F_i$ unused single allowances
at the two ends and the unused further allowances at the first edge. This
saves at least $F_i+D_i^++D_i^--s_i=e_i-s_i$. Thus with
\eqref{gapsaving} we obtain at least $|I|-s-s_i$ per longer gap.
There are at most $W$ such gaps, so the combined saving is at least
$h(|I|-s)-sW$. If $\kappa=0$, then every $F_i=2$. Counting the unused further
allowances at \emph{both} ends of each longer gap saves $2+2s_i=e_i$
in total. A one-edge gap saves at least two. Since at least $h-W$ gaps have one edge, in
this case we may increase the bound by $h-W$.

An excess over the allowances can occur only if both signs give
doubles of one label $i$. This requires $F_i=0$ and $s_i>0$,
so $\kappa \ge2$. Call a run $q\fw q'$ of that label \emph{shared} if
$q^-\in A'$ and $(q')^+\in B'$ are both double, and let $j$ count
these runs. At an unanchored edge the $1+s_i$ runs give at most
$1+s_i+j$ doubles, an excess of at most $(j-1)_+$. At a plus
anchor of label $i$ the first run, starting at $z^+$, gives no
plus double. The other $s_i$ runs give at most $s_i+j$ doubles,
with one single allowance still available. Thus the same bound
holds, with one extra unit if $j\ge1$ and the first run gives a
minus double. At a minus anchor the extra unit can arise only when the last
run gives a plus double.

After deducting further empty rows and omissions in $\Sigma$,
we claim that the total excess is at most
\begin{equation}\label{over}
 s(\ell-M-W)+\omega,\qquad
 \omega=\begin{cases}2s+h&\text{if }\kappa\ge2,\\0&\text{otherwise}.\end{cases}
\end{equation}
Consider only edges of $C$ with an excess, so $\kappa\ge2$. First set aside those $zz^+$ with $z^+\in A'$ or $z\in B'$, where
\eqref{emptycount} may already count empty rows. In the first case
$z^+$ has no spoke. Otherwise its spoke is ordinary and must bear
a plus, since a minus permits insertion of $v$. Temporarily retaining
this spoke puts $z$ in $A$ with a unique label and excludes plus
doubles by Claim~\ref{same}. Reverse for $z\in B'$. These positions lie
outside $J$, the retained spokes and the dual runs. Each determines only one edge of $C$ as $A'\cap B'=\varnothing$, giving at most $\ell-M-W$
such edges. At a plus anchor with an excess, $z\in A$ and $z^+$ bears
a dual spoke, so $z\notin B'$ and $z^+\notin A'$. Reverse for a
minus anchor. Thus no edge of $C$ set aside is anchored. Each excess is therefore at most
$j-1\le s$, giving the first term of \eqref{over}.

Consider a remaining edge $zz^+$ of $C$, in the order $z^+\fw z$. If a plus row $y$
precedes a plus double of a different label, then $y$ cannot satisfy
the first condition. Otherwise, since the double satisfies the second
condition, we could form the cycle in \eqref{cutcycle}. If $y$
follows a minus double $x$, then $y$ is empty. Indeed $y\ne z$
by Claim~\ref{same}. Join the three segments
\[
 z^+\fw x^-,\qquad x\fw y,\qquad y^+\fw z
\]
by $x^-vy^+$ and either $yz,xz^+$ or $yz^+,xz$, according as
$y$ satisfies the first or the second condition. The labels differ, and the
first segment is nontrivial since $x$ is double. The only possible
conflict occurs for $y=z^-$, when only the second condition can hold
and $c(xz)=c(vz)$. Since $x$ satisfies the first condition and $z$ has a plus mark,
$vz$ is dual. Its color repeats at $z$ and hence is unique
at $v$. Thus $z^+\in B$ with this unique label, so Claim~\ref{same} implies that
$x$ cannot satisfy the second condition, a contradiction.

Orient $C$ so that $a'\ge b'$. Since $\ell\ge s\ge s_i$ and $r\ge1$,
\[
 a'\ge\lceil b/2\rceil\ge\ell+1+s+\lceil r/2\rceil\ge2(1+s_i).
\]
At most $1+s_i$ plus rows have label $i$, so we can assign to its
runs distinct plus rows of other labels, fixed for all edges of $C$.
If a shared run contains the edge $zz^+$, or if at a plus anchor the
first run gives a minus double, this minus double precedes every
assigned row. They are all empty, enough for the entire excess.
Otherwise charge one unit to each shared run except the last.
At a minus anchor with an extra unit charge the last one too.
In every case each charged run has a later run of color $i$
giving a plus double. This follows for the extra unit from the
plus double of the last, anchored run.

An empty assigned row cancels its unit. Otherwise its vertex $y$
precedes the first shared minus double, hence also the first shared
plus double since no assigned row lies inside a dual run. Thus $y$
satisfies only the second condition. Fix a charged run $q\fw q'$ of order
$\mu$. At most
\[
 p-d-r-2s-(\mu-1)+2s_i-1\le t-2-\mu
\]
edges of $C$ can remain for this run. Indeed the $\mu-1$ internal edges of this run
are excluded. An anchor must have label $i$ and cannot come from
the run itself. Nor can it be the plus anchor of the next run of
$i$ in cyclic order, for then there is no later run of $i$ after
$q\fw q'$ in the order along $z^+\fw z$.

We show that at most one unit remains for a singleton and at most
two otherwise. Suppose at least two units remain for the run. Put $a_1=q^-$ and $b_1=(q')^+$.
At each such edge $zz^+$ of $C$, $y$ precedes $a_1$ along $z^+\fw z$, so $zz^+$ lies on $b_1\fw y$.
Take two such edges $zz^+$ and $z'z'^+$ of $C$ in order along this segment. At the first  edge $zz^+$, let $q_2$ start a later run of color $i$
giving a plus double $a_2=q_2^-$. Outside $q\fw q'$ the
successive segments of $C$ are
\[
 z^+\fw z',\quad z'^+\fw y,\quad y^+\fw a_1,\quad
 b_1\fw a_2,\quad q_2\fw z .
\]
Reorder them and add $v$ to form the cycle $H$
\begin{equation}\label{blockcycle}
 z^+\fw z'\,a_1\bw y^+\,v\,q_2\fw z\,a_2\bw b_1\,z'^+\fw y\,z^+ .
\end{equation}
At $z'z'^+$, the rows $a_1$ and $b_1$ satisfy the first and second
conditions, respectively, giving the chords $a_1z'$ and $b_1z'^+$.
At $zz^+$, the same conditions for $a_2$ and $y$, respectively,
give $a_2z$ and $yz^+$.
The spoke labels differ at $v$, and the plus marks ensure
compatibility with the forward edges at $y^+,q_2$. Here $z'^+\ne y$ since the edge $z'(z')^+$ was not
set aside, $a_2\ne b_1$ since $A',B'$ are disjoint, and $q_2\ne z$
since $a_2$ is double. If $y^+=a_1$, the represented chord $a_1z'$
avoids the spoke color by priority. If $z'=z^+$, then equality
$c(yz')=c(a_1z')$ would imply that $y$ satisfies the first condition
at $z'z'^+$ even though it precedes the plus double $a_1$. Thus $H$ is properly colored.

If $q=q'$, then $H$ in \eqref{blockcycle} misses only $q$. Count omissions directly
in column $q$. Apart from $a_1,b_1,z,z^+,z',z'^+$, any row $x$
of $C$ representing $q$ gives a dual spoke $qx$ to $H$. Indeed
$xq$ is a chord of $C$, and each edge of $H$ at $x$ is a cycle
edge of $C$, a spoke to $v$ or a chord represented at $x$.
The only new chords at these rows are $a_2z$ at $a_2$ and
$yz^+$ at $y$. Hence $xq$
avoids both incident colors by priority and the choice of $N_x$. By maximality of $\tau$, at most $\tau$
such rows represent $q$. Column $q$ cannot be used for a loss since
$q\notin U$, or for \eqref{gapsaving} since its run has no gap.
Since $s\ge s_i\ge1$, we have $\tau\le t-1-s-W\le t-2$
and $|I|\le t-1-M\le t-2$. Exclude the six possible exceptions
(only five if $z'=z^+$) and every row of $I$. The $p-1$
off-diagonal positions in column $q$ therefore give at least
\begin{equation}\label{singleton}
 (p-1)-6-\tau-|I|\ge d-t-4\ge t-4
\end{equation}
distinct omissions in $\Sigma$. By \eqref{singleton}, at most
$(t-3)-(t-4)=1$ unit remains.

Suppose $\mu\ge2$. For each edge $xx^+$ of $C$ surviving in $H$,
try replacing it by $x\,q'\bw q\,x^+$. There are $p-\mu-5$ trials, since
we lost $\mu-1$ internal edges, both boundary edges, $zz^+,z'z'^+,
yy^+$ and $a_2q_2$. Try also the four replacements
\[
 z'\,q'\bw q\,a_1,\quad b_1\,q'\bw q\,z'^+,\quad
 y\,q'\bw q\,z^+,\quad v\,q'\bw q\,q_2 .
\]
By the list of deleted edges only $b_1$ can occur twice on the
left and only $a_1$ twice on the right. In a trial $u\,q'\bw q\,w$ require
$u\in N_{q'}$ and $w\in N_q$. The joins $b_1q',qa_1$
are represented cycle edges and avoid the retained cycle edge
or represented chord, and also the spoke if $a_1=y^+$ by its plus
sign. Thus at most $2(t-1)$ trials lack a representative at one
of the two ends. Otherwise the joins at $q,q'$ are proper by
priority for cycle neighbors.

Each remaining trial must have a conflict at an outside end,
or we have a properly colored Hamilton cycle. Discard at most four for conflicts with the new chords at
$z,z^+,z',z'^+$, one per chord incidence since the other incident
edge must be replaced. A conflict with an original edge uses
$\pi_-(q')$ on the left or $\pi_+(q)$ on the right. At $a_2,y$ a conflict with the
represented chord forces an omission of $q$ outside the rows of
$I$, unused in \eqref{gapsaving} since the chord avoids the cycle
and spoke colors there. At $v$ the labels differ, and at $q_2$
the spoke color is unique there since it repeats at $v$. At $y^+\ne a_1$
a spoke conflict uses $\pi_-(q')$ for an ordinary plus or $\pi_0(q')$
for a dual spoke. These counts are unused in \eqref{gapsaving}.
Since $q\ne q'$, the two columns are distinct, and all repeated
targets on the same side were seen to be compatible. Hence we have
at least
\begin{equation}\label{return}
 (p-\mu-5)+4-2(t-1)-4=d-t-\mu-4\ge t-4-\mu
\end{equation}
further omissions. Subtracting \eqref{return} from $t-2-\mu$
leaves at most two units. Different runs use disjoint columns
outside $U$. At most $\sum_{i:\,s_i>0}(1+s_i)\le2s$ runs occur,
and each nonsingleton contains a gap. Thus at most $2s+h$ units
remain, proving \eqref{over}.

\medskip
\noindent\emph{Comparison of the bounds.}
Let $T_0$ be $pb$ less the count in \eqref{emptycount} plus the
allowances in \eqref{allow} and \eqref{extra}. We subtract the gap
saving $h(|I|-s)-sW$ and add the excess in \eqref{over}. Each additional
empty row or omission reduces the bound by one. The terms in $sW$
cancel, giving
\[
 T-\Sigma\le T_0-h(|I|-s)+s(\ell-M)+\omega .
\]
If $\kappa=0$ we retain the further saving $h-W$ for later use.

Subtract this upper bound from the lower bound for $T-\Sigma$
in \eqref{newlower}. Put $D_0=D^++D^-$ and $Z=2s-D_0\ge0$, so
$\kappa=2r+D_0-\sum_i e_i$. For $e=e_i^\sigma$, $m=D_i^\sigma$ and $y=s_i$, use
\[
 \binom{1+y-e}2+e(1+y-e)=\binom{1+y}2-\binom e2,\qquad
 \binom e2-ym=(e-m)y-\tfrac m2(1+2y-m).
\]
Indeed, $e-m=1$ is possible only if $m=y$. Since
$2y-m\le 2s-D^\sigma$, summing the second identity gives
\begin{align*}
 \sum_{i,\sigma}\left[\binom{e_i^\sigma}2-s_iD_i^\sigma\right]
 &\ge\sum_i F_i s_i-\tfrac12\sum_\sigma D^\sigma(1+2s-D^\sigma)\\
 &=\sum_i F_i s_i-s^2-\tfrac12D_0+\tfrac14[Z^2+(D^+-D^-)^2].
\end{align*}
The square in $D^+-D^-$ cancels on using
\[
 \binom{a'}2+\binom{b'}2+b'D^++a'D^-
 \ge\frac{b(b-2)}4+\frac{bD_0}2-\frac{(D^+-D^-)^2}4,
\]
where the difference is $(a'-b'-D^++D^-)^2/4$.

Substitute $p=d+t-1$, $d=2t+\delta$, $t=|I|+g+1+\ell$ and
$b=2\ell+2+r+2s+g+\delta$. The terms involving $g,\delta$ are
\[
 \tfrac\delta4(5\delta+10g+4|I|+12\ell+6r+8s+10)
 +g(t-\tfrac52+\tfrac r2-M+\tfrac g4)
 +\tfrac12(g+\delta)D_0.
\]
Their sum is nonnegative, and positive if $g+\delta>0$, since
$t\ge1+g+M$ and $\ell\ge1$ when $r=0$. Indeed, if $r=\ell=0$,
then $f=t-1$ and the bound on losses before subtracting $\Sigma$
in \eqref{newlower} is $2f-(p-f)=3f-p<0$.

Using $M=s+h$, the remaining terms give
\begin{align*}
0\ge{}&\kappa\ell-h-\omega+\tfrac r2+\tfrac{r^2}4+rs+s^2-s\sum_i e_i
 +\bigl(\tfrac r2+s-\tfrac12\bigr)D_0+\tfrac{Z^2}4
 +\sum_i(F_i-1-s_i)s_i .
\end{align*}
Substitute $\sum_i e_i=2r+D_0-\kappa$ and $D_0=2s-Z$. Completing the square
in $r,Z$ and dropping $s^2-\sum_i s_i^2+\sum_i(2-F_i)(s-s_i)\ge0$
gives
\begin{equation}\label{finalest}
 0\ge \tfrac14(r-Z)^2+\tfrac12(r+Z)+\kappa\ell-h-\omega .
\end{equation}
If $\kappa=1$, then $\omega=0$ and $\ell\ge h$. If $\kappa\ge2$, we have
$\kappa\ell\ge2(s+h)=h+\omega$. In either case $r>0$, contradicting \eqref{finalest}.

Suppose $\kappa=0$ and $r>0$. Then every $F_i=2$, so $Z=0$ and $\sum_i e_i>0$.
Choose $x\in I$ with a dual neighbor. Its row has at least $\ell$
off-diagonal omissions outside $J\cup\{v\}$. Each used for a loss
or a switch requires a distinct edge repeating a cycle color at
$x$, since $vx$ is absent. At most $\tau-1$ edges do so. Indeed,
each color occurring $j\ge2$ times at $x$ gives $j$ dual spokes
to $C_x$ by the star property and at most $j-1$ repetitions.
There is no excess when $\kappa=0$. Thus at least
$\ell-\tau+1\ge W-r+1$ further omissions are available. With the
saving $h-W$ from the gaps, \eqref{finalest} gives
\[
 0\ge r^2/4+r/2-h+(h-W)+(W-r+1)=(r-1)^2/4+3/4>0 .
\]

Finally suppose $r=0$. Then $\tau=s=h=\sum_i e_i=0$ and \eqref{finalest} forces
equality throughout. In particular $\delta=g=0$. Orient $C$ so
that $a'\ge b'$, whence $a'\ge b/2=t-|I|$. If $|I|=0$, choose $x\in A$
with $x^-\notin A$, possible since $0<a'\le d<p$. At $x^-x$ no
other plus row satisfies the first condition since $J$ is empty, and $x$
does not satisfy the second. Thus the plus allowance is unused.

If $|I|>0$, take $j\in I$. At $j^-j$ no plus row satisfies the second
condition by Claim~\ref{same} and the star property. Indeed, $j^-\notin A$ since $j$ has no spoke, and
$\cm(j)$ repeats at $j^-$, so cannot repeat at $j$. If $j^+\in A'$, the row $j^+$
does not satisfy the second condition since $c(j^+j)=\cp(j)$.
Each plus row $y$ satisfying the first condition gives \eqref{exchange4} with $j$ omitted. Since
$\tau=0$, the spoke $jj^-$ to this new cycle is ordinary. Its color
differs from $c(j^{--}j^-)$, so it equals $c(j^-y)$ and $y\notin N_{j^-}$.
But $j^-$ already omits $v$ and $I\setminus\{j\}$ by the column
count for \eqref{newlower}. Indeed, two vertices of $I$ flanking
$j^-$ would require both signs at an ordinary spoke. At most
$t-1-|I|<a'$ plus rows can therefore satisfy the first condition. The resulting
empty row was not counted in \eqref{emptycount}, since $j\notin A'$.
In either case the upper bound is strict, a contradiction.
\end{proof}

\section*{Declaration on the Use of Generative AI}
The authors used ChatGPT to explore proof strategies, develop and check mathematical arguments, and improve the exposition of this paper. The Introduction, including the historical background and the discussion of the literature, was written under the author's direction and reflects the author's own knowledge and understanding of the subject, with AI assistance in language polishing. The authors take full responsibility for the mathematical content of the manuscript.

\noindent\textbf{Funding.}
The National Natural Science Foundation of China provided support
to T.~Han (No.~12601682), R.~Li (Nos.~12571378 and 12131013)
and B.~Ning (No.~12371350). T.~Han also received support from the Shanxi Scholarship Council of China (No.~2026-137) and the Natural Science Foundation of Shanxi Province
(No.~202603021220585).\par

{\small
\hypersetup{urlcolor=black}
\bibliographystyle{plain}

}

\begingroup\small\raggedright
\setlength{\parindent}{0pt}
\medskip
\textsc{Tingting Han}\\
School of Mathematical Sciences and Shanxi Key Laboratory of Cryptography and Data Securit, Shanxi Normal University, Taiyuan, Shanxi 030031, China\\
\href{mailto:hantingting@sxnu.edu.cn}{\texttt{hantingting@sxnu.edu.cn}}

\medskip
\textsc{Ruonan Li}\\
School of Mathematics and Statistics and Xi'an--Budapest Joint Research Center for Combinatorics,\\
Northwestern Polytechnical University, Xi'an, Shaanxi 710129, China\\
\href{mailto:rnli@nwpu.edu.cn}{\texttt{rnli@nwpu.edu.cn}}

\medskip
\textsc{Bo Ning}\\
College of Computer Science and College of Cryptology and Cyber Security,\\
Nankai University, Tianjin 300350, China\\
\href{mailto:bo.ning@nankai.edu.cn}{\texttt{bo.ning@nankai.edu.cn}}
\par\endgroup
\end{document}